\documentclass[12pt]{article}

\usepackage[T1]{fontenc}
\usepackage[english]{babel}

\usepackage{amsmath,amssymb,amsthm,mathrsfs,calrsfs}
\numberwithin{equation}{section}

\usepackage{array,graphicx,titlesec,caption}

\usepackage[textwidth=450pt, textheight=690pt, footskip=30pt, hcentering]{geometry}
\usepackage[justification=centering]{caption}

\renewcommand{\arraystretch}{1.2}
\renewcommand{\thesection}{\S~\arabic{section}.}
\titleformat{\section}{\normalfont\normalsize\bfseries}{\thesection}{0.5em}{}

\DeclareMathOperator{\vth}{\vartheta}

\renewcommand{\le}{\leqslant}
\renewcommand{\ge}{\geqslant}

\newcommand{\nsum}[1]{\sideset{}{^{(#1)}}\sum}

\newtheoremstyle{sc-head}{\topsep}{\topsep}{\itshape}{}{\scshape}{.}{.5em}{}
\theoremstyle{sc-head}
\newtheorem{theorem}{Theorem}
\newtheorem{lemma}{Lemma}

\newtheorem{corollary}{Corollary}

\newtheoremstyle{proofstyle}{\topsep}{\topsep}{\upshape}{}{\scshape}{.}{.5em}{}
\theoremstyle{proofstyle}
\newtheorem*{remark}{Remark}

\makeatletter
\renewenvironment{proof}[1][\proofname]{\par
  \pushQED{\qed}\normalfont \topsep6\p@\@plus6\p@\relax
  \trivlist\item[\hskip\labelsep\scshape #1\@addpunct{.}]\ignorespaces
}{\popQED\endtrivlist\@endpefalse}
\makeatother

\title{\large\textbf{A Family of Subsets of the Natural Numbers \\ with Very Small Asymptotic Densities}}
\author{{\normalsize\scshape M.A.~Korolev}\thanks{Steklov Mathematical Institute of Russian Academy of Sciences, Moscow, Russia. E-mail: \texttt{korolevma@mi-ras.ru}}}
\date{} 

\begin{document}
\maketitle

\begin{abstract}
In this paper, we study a family of subsets of the natural numbers associated with the function $s(n) = n - \nu_{2}(n)$ and having abnormally small yet positive asymptotic densities. Here, $\nu_2(n)$ denotes the exponent of the highest power of $2$ dividing an integer $n \ge 1$.

Bibliography: 7 items.
\end{abstract}
\vspace{1em}

\section{Introduction}

Let $\nu_2(n)$ denote the exponent of the highest power of $2$ dividing an integer $n \ge 1$, and let $s(n) = n - \nu_2(n)$. Although the sequence of values of the function $s(n)$ is included in the OEIS---Sloane's On-Line Encyclopedia of Integer Sequences \cite{OEIS}---to the best of the author's knowledge, it has not attracted any noticeable interest. One can perhaps only point out its indirect connection with a problem by D.\,K.~Faddeev, published in the journal \emph{Matematicheskoe Prosveshchenie} in 1960: prove that for any positive integer $N$ there exists an index $n$ such that the numerator of the reduced fraction equal to
\begin{equation}\label{lab_1_1}
\frac{2}{1} + \frac{2^2}{2} + \frac{2^3}{3} + \dots + \frac{2^n}{n}
\end{equation}
is divisible by $2^N$ (see~\cite[p.~255, Problem 28]{Faddeev_1960}).\footnote{Subsequently, this problem was included in collections of Olympiad-style problems (see, for example, \cite[\S 3.3, Problem 3.139]{Alfutova_Ustinov_2027}; \cite[p.~278, Remark 3 to Problem $1.2''$]{Belov_2020}), as well as in textbooks on $p$\,-adic analysis (see~\cite[\S 15, Example 15.7]{Katok_2004}; \cite[Ch.~4, \S 2, Exercise 7]{Cobliz_1982}; \cite[Ch.~5, Exercise 11]{Robert_2000}).} Clearly, the quantities $s(m)$, $m = 1,2,\ldots, n$, represent the exponents of the powers of $2$ dividing the numerators of the terms in the sum (\ref{lab_1_1}) after all possible cancellations.

Meanwhile, one can associate with the function $s(n)$ a family of subsets of the natural numbers having abnormally small, yet still positive, asymptotic densities. The aim of the present note is to describe such sets.

Let $k \ge 0$ be an integer. Denote by $M_k$ the set of all positive integers $a$ that can be represented in the form $a = s(n)$ in exactly $k$ ways, and define $A_k$ and $B_k$ as the sets of even and odd elements of $M_k$, respectively.

Furthermore, for any subset $H$ of the natural numbers, let $H(x)$ denote the number of its elements not exceeding $x$. By the asymptotic density of $H$ we mean the limit as $x \to +\infty$ of the ratio $H(x)/x$, provided, of course, that it exists.

The main result of the present paper is the derivation of asymptotic formulas of the form
\[
A_k(x) = \alpha_k \, x + O(R), \qquad B_k(x) = \beta_k \, x + O(R),\quad R = R(x) = (\ln{x})(\ln\ln{x})^2,\quad x\to +\infty,
\]
where $\alpha_k, \beta_k$ are constants depending only on $k$ (Theorems~\ref{th_1} and \ref{th_2}).

An interesting feature of these formulas is that as $k$ grows, the asymptotic densities $\alpha_k$ and $\beta_k$ tend to zero very rapidly. For instance, the rate of decay of $\alpha_k$ turns out to be close to $2^{-(\omega_k + 1)}$, where the terms of the sequence $\omega_s$ are defined by the recurrence relation
\begin{equation}\label{lab_1_2}
\omega_{s+1} = \omega_s + 2^{\omega_s}
\end{equation}
with the initial condition $\omega_1 = 2$ (Theorem~\ref{th_3}; see Table \ref{tab_2}).

Throughout the paper, the following notation is used: for a fixed $\varrho \ge 0$, $E_n(\varrho)$ is the sequence defined by the relations
\[
E_1(\varrho) = 2^\varrho, \qquad E_{n+1}(\varrho) = 2^{E_n(\varrho)};
\]
and $E_n = E_n(1)$. By $\mathscr{F}(r)$ and $\mathscr{G}(r)$ we denote the sets of all positive terms of the arithmetic progressions $2^r - r \pmod{2^{r+1}}$ and $2^r + r \pmod{2^{r+1}}$, respectively. Next, for $x \ge E_n$, let $L_n(x)$ denote the $n$-th iterated base-$2$ logarithm: $L_{1}(x) = \log_{2}x$, $L_{n}(x) = \log_{2}L_{n-1}(x)$. The symbol $L_{*}(x)$ denotes the piecewise constant function equal to $n$ for all $x$ satisfying $E_{n}\leqslant x < E_{n+1}$. Finally, the symbols $\theta, \theta',\theta_{1}, \theta_{1}',\ldots$ denote certain numbers not exceeding $1$ in absolute value, which are, in general, different in different relations. All other notation is introduced as the exposition progresses.

\section{Auxiliary Statements}

In this section, we collect auxiliary statements establishing a connection between the representability of a number $a$ in the form $a = s(n)$ and the membership of $a$ in arithmetic progressions of a special form.

\begin{lemma}\label{lemma_1}
Let $n = 2^{r}m$, where $r \ge 0$ is an integer and $m \ge 1$ is odd. The equality $a = s(n)$ holds if and only if $a$ belongs to $\mathscr{F}(r)$.
\end{lemma}

\begin{proof}
Indeed, the equality $a = s(n)$ implies that $a = 2^{r}m - r$. Since $m$ is odd, we have
\[
a \equiv 2^r - r \pmod{2^{r+1}}.
\]
Conversely, if $a \in \mathscr{F}(r)$, then $a = 2^r - r + 2^{r+1} \ell$ for some $\ell \ge 0$. Setting $n = 2^{r}(2\ell + 1)$, we obtain $a = s(n)$.
\end{proof}

\begin{lemma}\label{lemma_2}
Let $R > r \ge 0$. The progressions $\mathscr{F}(R)$ and $\mathscr{F}(r)$ have a nonempty intersection if and only if
\begin{equation}\label{lab_2_1}
R \in \mathscr{G}(r).
\end{equation}
If condition \eqref{lab_2_1} holds, then $\mathscr{F}(R)$ is entirely contained in $\mathscr{F}(r)$.
\end{lemma}

\begin{proof}
Let $a$ be a common term of the progressions $\mathscr{F}(R)$ and $\mathscr{F}(r)$. Then for some nonnegative integers $u$ and $v$, we have
\[
a = 2^r - r + 2^{r+1} u = 2^R - R + 2^{R+1} v.
\]
Since $R \ge r + 1$, the numbers $2^R$ and $2^{R+1}v$ are divisible by $2^{r+1}$. Hence,
\[
a \equiv 2^r - r \equiv -R \pmod{2^{r+1}},
\]
and therefore
\[
R \equiv r - 2^r \equiv 2^r + r \pmod{2^{r+1}}.
\]
Conversely, if $R$ belongs to the set $\mathscr{G}(r)$, then
\[
R = r + 2^r(2w + 1) \quad \text{for some } w \ge 0.
\]
Consequently, every number in $\mathscr{F}(R)$ has the form
\[
2^R - R + 2^{R+1} t = 2^r - r + 2^{r+1}\bigl(2^{R-r-1}(2t + 1) - w - 1\bigr)
\]
and clearly belongs to $\mathscr{F}(r)$.
\end{proof}

\begin{lemma}\label{lemma_3}
If nonnegative integers $r_{1}, r_{2}, \ldots, r_{n}$ satisfying $r_{1} < r_{2} < \ldots < r_{n}$ are such that the sets $\mathscr{F}(r_1), \mathscr{F}(r_2), \dots, \mathscr{F}(r_n)$ have a nonempty intersection, then they satisfy the congruences
\begin{equation}\label{lab_2_2}
\begin{gathered}
r_2 \equiv r_1 + 2^{r_1} \pmod{2^{r_1+1}}, \\
r_3 \equiv r_2 + 2^{r_2} \pmod{2^{r_2+1}}, \\
\ldots \\
r_n \equiv r_{n-1} + 2^{r_{n-1}} \pmod{2^{r_{n-1}+1}}.
\end{gathered}
\end{equation}
In particular, they satisfy the inequalities
\[
r_{2}\geqslant E_{1}(r_{1}),\quad r_{i+1} > E_i(r_1), \qquad i = 2, \dots, n - 1.
\]
The converse is also true: if a strictly increasing sequence of nonnegative integers $r_1$, $r_2$, $\dots$, $r_n$ satisfies the system of congruences \eqref{lab_2_2}, then the intersection of the progressions 
\[
\mathscr{F}(r_1),\quad  \mathscr{F}(r_2), \quad \dots, \quad \mathscr{F}(r_n) 
\]
is nonempty \textup{(}in which case this intersection coincides with $\mathscr{F}(r_n)$\textup{)}.
\end{lemma}

This statement is an immediate consequence of Lemma~\ref{lemma_2}.

\begin{lemma}\label{lemma_4}
Let $a$ be a given positive integer. The equation $s(n) = a$ has exactly $k$ solutions if and only if $a$ belongs to exactly $k$ distinct progressions $\mathscr{F}(r)$, $r \ge 0$.
\end{lemma}

This statement is an immediate consequence of Lemma~\ref{lemma_1}.

\begin{lemma}\label{lemma_5}
For every $k \ge 1$, there exist positive integers $a$ for which the equation $s(n) = a$ has exactly $k$ solutions.
\end{lemma}

\begin{proof}
Define the numbers $r_1, r_2, \dots, r_k$ by the relations
\[
r_1 = 0, \quad r_2 = r_1 + 2^{r_1}, \quad r_3 = r_2 + 2^{r_2}, \quad \dots, \quad r_k = r_{k-1} + 2^{r_{k-1}}
\]
and consider the numbers $a$ in the progression $\mathscr{F}(r_{k})$ of the form
\begin{equation}\label{lab_2_3}
a = 2^{r_k} - r_k + 2^{r_k + 1} t = 2^{r_k}(2t + 1) - r_k, \qquad 0 \le t < \frac{1}{2}\cdot 2^{2^{\scriptstyle r_k}} - 1.
\end{equation}

All of them belong to the intersection of the progressions $\mathscr{F}(r_{i})$, $1\leqslant i \leqslant k$, and by Lemma~\ref{lemma_4} are representable in the form $a = s(n)$ in at least $k$ ways.

We now show that for each of these numbers there exists no progression $\mathscr{F}(r)$, $r > r_k$, containing $a$. Suppose the contrary: $a \in \mathscr{F}(r)$ for some $r > r_k$. By Lemma~\ref{lemma_1}, $r$ belongs to the progression $\mathscr{G}(r_k)$ and therefore has the form
\[
r = 2^{r_k}(2u + 1) + r_k, \qquad u \geqslant 0.
\]
In particular, $r$ satisfies the inequality
\[
r \ge 2^{r_k} + r_k.
\]
Since $a$ is contained in $\mathscr{F}(r)$, we have
\begin{equation}\label{lab_2_4}
a = 2^r(2v + 1) - r \ge 2^r - r \ge 2^{2^{\scriptstyle r_k} + r_k} - 2^{2^{r_k}} - r_k = 2^{r_k}\bigl(2^{2^{\scriptstyle r_k}} - 1\bigr) - r_k.
\end{equation}
On the other hand, from \eqref{lab_2_3} we deduce that
\[
a < 2^{r_k}\biggl(2\Bigl(\frac{1}{2} \cdot 2^{2^{\scriptstyle r_k}} - 1\Bigr) + 1\biggr) - r_k = 2^{r_k}\bigl(2^{2^{\scriptstyle r_k}} - 1\bigr) - r_k.
\]
The latter inequality contradicts \eqref{lab_2_4}.

We next show that the numbers $a$ in \eqref{lab_2_3} cannot belong to a progression $\mathscr{F}(r)$, where $r$ is an arbitrary integer satisfying $r_i < r < r_{i+1}$, $1 \le i < k$. Indeed, otherwise $r$ would belong to the progression $\mathscr{G}(r_i)$ and hence would have the form $r = r_i + 2^{r_i}(2w + 1)$. However, no integers of this form satisfying $r < r_{i+1} = r_i + 2^{r_i}$ exist. The lemma is proved.
\end{proof}

\begin{remark}
As $r_1$, one could also take an arbitrary positive integer not belonging to the union of the progressions $\mathscr{G}(r)$, $r \geqslant 0$. Then the numbers $a$ defined in \eqref{lab_2_3} will not belong to any progression $\mathscr{F}(r)$ with $0 \le r < r_1$ either. One can show that the numbers $r_1$ possessing this property form a set of positive asymptotic density.
\end{remark}

\section{Construction of the Sets $\boldsymbol{M_{k}}$, $\boldsymbol{A_{k}}$, and $\boldsymbol{B_{k}}$}

We say that the progression $\mathscr{F}(r)$ properly contains the progression $\mathscr{F}(R)$ if $r < R$, $\mathscr{F}(R) \subset \mathscr{F}(r)$, and $r$ is the largest integer with this property, that is, if there exists no integer $\varrho$ satisfying $r < \varrho < R$ such that
\begin{equation}\label{lab_3_1}
\mathscr{F}(R) \subset \mathscr{F}(\varrho) \subset \mathscr{F}(r).
\end{equation}
By Lemma~\ref{lemma_2}, the chain \eqref{lab_3_1} holds if and only if the congruences
\[
R \equiv \varrho + 2^{\varrho} \pmod{2^{\varrho+1}}, \qquad \varrho \equiv r + 2^{r} \pmod{2^{r+1}}
\]
are satisfied, or, equivalently, when $R$ belongs to the progression $\mathscr{G}(\varrho)$ and $\varrho$ belongs to the progression $\mathscr{G}(r)$. From this, in particular, it follows that whenever \eqref{lab_3_1} holds, the integer $R$ is contained in the set
\[
\mathscr{H}(r) = \bigcup_{\substack{\varrho \in \mathscr{G}(r) \\ \varrho > r}} \mathscr{G}(\varrho).
\]
Thus, the condition $R \notin \mathscr{H}(r)$ is necessary for $\mathscr{F}(r)$ to properly contain $\mathscr{F}(R)$. This condition is also sufficient.

\begin{lemma}\label{lemma_6}
The progression $\mathscr{F}(r)$ properly contains the progression $\mathscr{F}(R)$ if and only if the integer $R$ belongs to the set $\mathscr{G}_{r} = \mathscr{G}(r) \setminus \mathscr{H}(r)$.
\end{lemma}

\begin{proof}
Let $R \in \mathscr{G}_{r}$. Since $\mathscr{G}_{r} \subset \mathscr{G}(r)$, we have $R \in \mathscr{G}(r)$, and hence $\mathscr{F}(R)$ is contained in $\mathscr{F}(r)$ by Lemma~\ref{lemma_2}. If, moreover, $\mathscr{F}(R)$ were contained in some progression $\mathscr{F}(\varrho)$ with $\varrho > r$, then we would have $R \in \mathscr{G}(\varrho)$. On the other hand, the intersection of $\mathscr{F}(r)$ and $\mathscr{F}(\varrho)$ would be nonempty (as it contains $\mathscr{F}(R)$), so by Lemma~\ref{lemma_2} the integer $\varrho$ would belong to the progression $\mathscr{G}(r)$. But then $R$ would lie in the set $\mathscr{H}(r)$, which contradicts the hypothesis. Thus, $\mathscr{F}(r)$ properly contains $\mathscr{F}(R)$. The necessity of the condition was established above.
\end{proof}

\begin{figure}[htbp]
  \centering
  \includegraphics[width=0.95\textwidth]{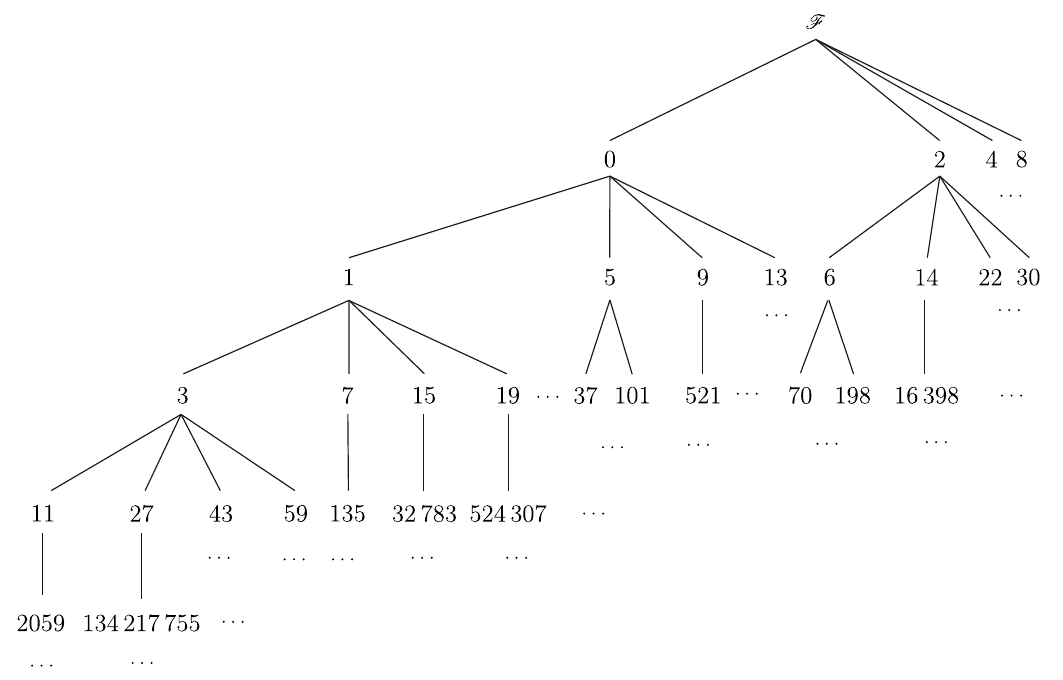}
  \caption{The graph of progressions. For brevity, the vertices are labeled <<$r$>> instead of <<$\mathscr{F}(r)$>>.}
  \label{fig_1}
\end{figure}

Consider the graph (Figure~\ref{fig_1}) whose vertices correspond to the set of progressions $\mathscr{F}(r)$ augmented by the ``trivial'' progression $\mathscr{F} = \mathbb{N} \cup \{0\}$ (the latter corresponds to the root vertex). An edge connects the vertex $\mathscr{F}(r)$ (or $\mathscr{F}$) with the vertex $\mathscr{F}(R)$, $R > r$, if and only if $\mathscr{F}(r)$ properly contains $\mathscr{F}(R)$. In what follows, we will refer to $\mathscr{F}(r)$ simultaneously as a progression and as a vertex of the graph; this should not cause any confusion.

Define $\mathscr{M}_{k}$ as the set of integers $r$ for which the vertex $\mathscr{F}(r)$ is at distance $k$ from the root $\mathscr{F}$. Then, by Lemma~\ref{lemma_4}, $M_{k}$ coincides with the set of positive integers $a$ in the union of the progressions $\mathscr{F}(r)$, $r\in \mathscr{M}_{k}$, that do not belong to any progression $\mathscr{F}(R)$, $R\in \mathscr{M}_{\ell}$, $\ell>k$.

Lemma~\ref{lemma_6} leads to an inductive method for constructing the sets $\mathscr{M}_{k}$, $k \geqslant 1$.

We first describe the construction of the set $\mathscr{M}_{1}$.

First of all, we include the number $\varrho_{1} = 0$ in $\mathscr{M}_{1}$ and remove from $\mathscr{F}$ all elements of the progression $\mathscr{G}(0) = \{\varrho:\,\varrho \equiv 1 \pmod{2}\}$. This yields the set
\[
\mathscr{F}_{1} = \mathscr{F} \setminus \mathscr{G}(0) = \{0, 2, 4, 6, 8, 10, 12, 14, 16, 18, 20, 22, 24, \dots\}.
\]
We next include in $\mathscr{M}_{1}$ its smallest element exceeding $0$, namely $\varrho_{2} = 2$, and remove from $\mathscr{F}_{1}$ all elements of the progression $\mathscr{G}(2) = \{\varrho:\,\varrho \equiv 6 \pmod{8}\}$. This yields the set
\[
\mathscr{F}_{2} = \mathscr{F}_{1} \setminus \mathscr{G}(2) = \mathscr{F} \setminus (\mathscr{G}(0) \cup \mathscr{G}(2)) = \{0, 2, 4, 8, 10, 12, 18, 20, 24, \dots\}.
\]
We then include in $\mathscr{M}_{1}$ its smallest element exceeding $0$ and $2$, namely $\varrho_{3} = 4$, and remove from $\mathscr{F}_{2}$ all elements of the progression $\mathscr{G}(4) = \{\varrho:\,\varrho \equiv 20 \pmod{32}\}$. This yields the set
\[
\mathscr{F}_{3} = \mathscr{F}_{2} \setminus \mathscr{G}(4) = \mathscr{F} \setminus (\mathscr{G}(0) \cup \mathscr{G}(2) \cup \mathscr{G}(4)) = \{0, 2, 4, 8, 10, 12, 18, 24, \dots\}.
\]
We include in $\mathscr{M}_{1}$ its smallest element exceeding $0, 2$, and $4$, namely $\varrho_{4} = 8$, and repeat the same procedure inductively.

Suppose that at a given step an element $\varrho_{m}$ ($\varrho_{1} < \varrho_{2} < \dots < \varrho_{m-1} < \varrho_{m}$) has been included in $\mathscr{M}_{1}$. We remove from the set
\[
\mathscr{F}_{m-1} = \mathscr{F} \setminus \left( \bigcup_{i=1}^{m-1} \mathscr{G}(\varrho_{i}) \right)
\]
the progression $\mathscr{G}(\varrho_{m})$, and take as $\varrho_{m+1}$---the next element of $\mathscr{M}_{1}$ after $\varrho_{m}$---the smallest integer in the set
\[
\mathscr{F}_{m} = \mathscr{F}_{m-1} \setminus \mathscr{G}(\varrho_{m}) = \mathscr{F} \setminus \left( \bigcup_{i=1}^{m} \mathscr{G}(\varrho_{i}) \right)
\]
exceeding $\varrho_{1}, \varrho_{2}, \dots, \varrho_{m}$. We continue this process indefinitely.

Clearly, all elements $R$ of the set thus constructed possess the required property: the progression $\mathscr{F}(R)$ is properly contained in the trivial progression $\mathscr{F}$. We now show that every integer $r$ for which the vertex $\mathscr{F}(r)$ lies at unit distance from the root also belongs to the constructed set.

Suppose the contrary: the vertex $\mathscr{F}(r)$ lies at unit distance from the root, yet $\varrho_{m} < r < \varrho_{m+1}$. This is possible only if the integer $r$ was removed at one of the first $m$ steps of the construction. Consequently, $r \in \mathscr{G}(\varrho_{i})$ for some $1 \leqslant i \leqslant m$. By Lemma~\ref{lemma_2}, $\mathscr{F}(r)$ is contained in the progression $\mathscr{F}(\varrho_{i})$, which clearly differs from the trivial progression $\mathscr{F}$. Hence, the vertex of the graph corresponding to $\mathscr{F}(r)$ is at distance at least $2$ from the root $\mathscr{F}$, contradicting our assumption.

We now describe the construction of $\mathscr{M}_{k}$ for $k \geqslant 2$.

Suppose that $\varrho_{1}$ is the smallest element of $\mathscr{M}_{k-1}$. We include in $\mathscr{M}_{k}$ the smallest element $\sigma_{1}$ of the progression $\mathscr{G}(\varrho_{1})$ and remove from $\mathscr{G}(\varrho_{1})$ all elements of the progression $\mathscr{G}(\sigma_{1})$. Let $\sigma_{2}$ be the smallest element of the set $\mathscr{G}^{(1)} = \mathscr{G}(\varrho_{1}) \setminus \mathscr{G}(\sigma_{1})$ exceeding $\sigma_{1}$. We include $\sigma_{2}$ in $\mathscr{M}_{k}$ and remove from $\mathscr{G}^{(1)}$ all elements of the progression $\mathscr{G}(\sigma_{2})$. This yields the set
\[
\mathscr{G}^{(2)} = \mathscr{G}^{(1)} \setminus \mathscr{G}(\sigma_{2}) = \mathscr{G}(\varrho_{1}) \setminus \bigcup_{i=1}^{2} \mathscr{G}(\sigma_{i}).
\]
Let $\sigma_{3}$ be its smallest element. We include $\sigma_{3}$ in $\mathscr{M}_{k}$, remove from $\mathscr{G}^{(2)}$ all elements of the progression $\mathscr{G}(\sigma_{3})$, and so on.

In general, if at a given step an element $\sigma_{m}$ ($\sigma_{1} < \sigma_{2} < \dots < \sigma_{m-1} < \sigma_{m}$) has been included in $\mathscr{M}_{k}$, we remove from the set $\mathscr{G}^{(m-1)} = \mathscr{G}(\varrho_{1}) \setminus \bigcup_{i=1}^{m-1} \mathscr{G}(\sigma_{i})$ the progression $\mathscr{G}(\sigma_{m})$ and place into $\mathscr{M}_{k}$ the smallest element $\sigma_{m+1}$ of the set
\[
\mathscr{G}^{(m)} = \mathscr{G}(\varrho_{1}) \setminus \bigcup_{i=1}^{m} \mathscr{G}(\sigma_{i}) = \mathscr{G}^{(m-1)} \setminus \mathscr{G}(\sigma_{m})
\]
exceeding $\sigma_{1}, \dots, \sigma_{m}$. We continue this process indefinitely. As a result, we obtain the set $\mathscr{G}_{\varrho_{1}}$ consisting of the elements $\sigma_{1} < \sigma_{2} < \dots < \sigma_{m} < \dots$ and coinciding with the set
\[
\mathscr{G}(\varrho_{1}) \setminus \bigcup_{i=1}^{\infty} \mathscr{G}(\sigma_{i}).
\]
We then apply the procedure described above to the sets $\mathscr{G}(\varrho_{2})$, $\mathscr{G}(\varrho_{3}), \ldots$, $\mathscr{G}(\varrho_{s}), \ldots$, where $\varrho_{1} < \varrho_{2} < \dots < \varrho_{s} < \dots$ are all the elements of $\mathscr{M}_{k-1}$. In this way, we obtain the sets
\[
\mathscr{G}_{\varrho_{s}} = \mathscr{G}(\varrho_{s}) \setminus \bigcup_{i=1}^{\infty} \mathscr{G}(\sigma_{i, s}), \qquad s = 2, 3, \dots,
\]
consisting of the elements $\sigma_{1, s} < \sigma_{2, s} < \dots < \sigma_{m, s} < \dots$. The desired set $\mathscr{M}_{k}$ then coincides with the disjoint union of the sets $\mathscr{G}_{\varrho_{s}}$, $s = 1, 2, \dots$:
\[
\mathscr{M}_{k} = \bigsqcup_{s=1}^{+\infty} \mathscr{G}_{\varrho_{s}} = \bigsqcup_{\varrho \in \mathscr{M}_{k-1}} \mathscr{G}_{\varrho}.
\]
Indeed, we first observe that the sets $\mathscr{G}_{\varrho}$, $\varrho \in \mathscr{M}_{k-1}$, are pairwise disjoint. This follows from the fact that each set $\mathscr{G}_{\varrho}$ lies in the progression $\mathscr{G}(\varrho)$, while the progressions $\mathscr{G}(\varrho)$ corresponding to elements $\varrho$ of $\mathscr{M}_{k-1}$ are disjoint. In fact, suppose $\varrho', \varrho'' \in \mathscr{M}_{k-1}$ with $\varrho' < \varrho''$, and assume that $\mathscr{G}(\varrho')$ and $\mathscr{G}(\varrho'')$ have a nonempty intersection. Then we necessarily have $\varrho'' \in \mathscr{G}(\varrho')$, so that $\mathscr{F}(\varrho'') \subset \mathscr{F}(\varrho')$. Consequently, the vertices corresponding to the progressions $\mathscr{F}(\varrho')$ and $\mathscr{F}(\varrho'')$ cannot lie at the same distance from the root.

Next, if $r$ belongs to the union $\bigsqcup_{\varrho \in \mathscr{M}_{k-1}} \mathscr{G}_{\varrho}$, then $r \in \mathscr{G}_{\varrho}$ for some $\varrho \in \mathscr{M}_{k-1}$. Since $\mathscr{G}_{\varrho}$ is contained in $\mathscr{G}(\varrho)$, it follows from Lemma~\ref{lemma_2} that the progression $\mathscr{F}(r)$ is entirely contained in $\mathscr{F}(\varrho)$, and hence lies at distance at least $k$ from the root $\mathscr{F}$. However, by Lemma~\ref{lemma_6}, $\mathscr{F}(r)$ is properly contained in $\mathscr{F}(\varrho)$, so the distance in question is equal to $k$.

Conversely, suppose that the vertex $\mathscr{F}(r)$ lies at distance $k$ from the root $\mathscr{F}$. Then the progression $\mathscr{F}(r)$ is properly contained in some progression $\mathscr{F}(\varrho)$, where the distance from the vertex $\mathscr{F}(\varrho)$ to the root is $k - 1$. If such an $r$ does not belong to $\mathscr{G}_{\varrho}$, then by Lemma~\ref{lemma_6} this means that $r$ belongs to some progression $\mathscr{G}(\varrho')$ with $\varrho' > \varrho$, and therefore $\mathscr{F}(r) \subset \mathscr{F}(\varrho') \subset \mathscr{F}(\varrho)$. Consequently, the distance from $\mathscr{F}(r)$ to the root exceeds $k$, which contradicts our assumption.

The procedures described above lead to the sets
\begin{align*}
\mathscr{M}_{1} &= \{0, 2, 4, 8, 10, 12, 16, 18, 24, 26, 28, 32, 34, 36, 40, 42, 44, 48, 50, \\
      &\qquad 56, 58, 60, 64, 66, 68, 72, 74, 76, 80, 82, 88, 90, 96, 98, 100, \dots\}, \\
\mathscr{M}_{2} &= \{1, 5, 9, 6, 13, 14, 17, 20, 21, 22, 25, 29, 30, 33, 38, 41, 45, 46, 49, 52, 53, \\
      &\qquad 54, 57, 61, 62, 65, 69, 73, 77, 78, 81, 84, 85, 86, 89, 93, 94, 97, \dots\}, \\
\mathscr{M}_{3} &= \{3, 7, 15, 19, 23, 31, 35, 39, 47, 51, 55, 63, 67, 70, 71, 79, 83, 87, 95, 99, \dots\}, \\
\mathscr{M}_{4} &= \{11, 27, 43, 59, 75, 91, \dots\} \quad \text{and so on}
\end{align*}
(all elements of $\mathscr{M}_{k}$ for $k \geqslant 5$, as is easily verified, exceed $100$).

\section{Estimates for Certain Multiple Sums}

By $\nsum{n}$ we agree to denote the sum over all tuples of nonnegative integers $(r_{1}, \ldots, r_{n})$ satisfying conditions \eqref{lab_2_2}.

\begin{lemma}\label{lemma_7}
Let $n \geqslant 1$ and $x \geqslant E_{n}$, and let
\[
U_{n}(x) = \nsum{n}_{2^{r_{n}} \geqslant x} 2^{-(r_{n}+1)}.
\]
Then the following inequalities hold:
\[
U_{n}(x) \leqslant
\begin{cases}
2/x, & \text{if }\;\; n = 1, \\[2ex]
(2/x)\cdot L_{2}(x) \ldots L_{n}(x), & \text{if }\;\; n \geqslant 2.
\end{cases}
\]
\end{lemma}

\begin{proof}
Throughout what follows, we agree to write $L_{j}$ instead of $L_{j}(x)$ for $j\geqslant 1$. If $n = 1$, then setting $m = [L_{1}]$, we have
\[
U_{1}(x) \leqslant \sum_{r_{1}=m}^{+\infty} \frac{1}{2^{r_{1}+1}} = \frac{1}{2^{m}} \leqslant \frac{2}{x}.
\]
Now let $n \geqslant 2$. We split $U_{n}(x)$ into the sum $V_{n}(x) + W_{n}(x)$, where the first and second terms correspond, respectively, to the conditions
\[
2^{r_{n-1}} \geqslant L_{1} \quad \text{and} \quad 2^{r_{n-1}} < L_{1}.
\]
Next, for fixed $r_{1}, \dots, r_{n-1}$, the index $r_{n}$ runs through the integers of the form
\begin{equation}
r_{n} = r_{n-1} + 2^{r_{n-1}}(2t + 1),\quad t = 0,1,2,\ldots\;.
\end{equation}
Consequently,
\begin{multline*}
V_{n}(x) \leqslant \nsum{n-1}_{2^{r_{n-1}} \geqslant L_{1}}\; \sum_{t=0}^{+\infty} 2^{-(r_{n-1} + 1 + 2^{\scriptstyle r_{n-1}}(2t+1))} = \\
= \nsum{n-1}_{2^{r_{n-1}} \geqslant L_{1}}\frac{2^{-(r_{n-1}+1)}}{2^{2^{\scriptstyle r_{n-1}\mathstrut}}-2^{-2^{\scriptstyle r_{n-1}\mathstrut}}}\leqslant
\frac{1}{x-x^{-1}}\;\nsum{n-1}_{2^{r_{n-1}} \geqslant L_{1}}2^{-(r_{n-1}+1)} = \frac{U_{n-1}(L_{1})}{x-x^{-1}}.
\end{multline*}
Next, in the expression
\[
W_{n}(x) = \nsum{n-1}_{2^{r_{n-1}}<L_{1}}\;\sum\limits_{2^{r_{n}}\geqslant x}2^{-(r_{n}+1)},
\]
the inner sum clearly does not exceed $x^{-1}$. At the same time, by \eqref{lab_2_2}, any tuple $r_{1},\ldots, r_{n-1}$ corresponding to the terms of the outer sum satisfies the inequalities
\[
r_{n-1}>2^{r_{n-2}},\quad r_{n-2}>2^{r_{n-3}},\quad\ldots,\quad r_{2}\geqslant 2^{r_{1}},\quad r_{1}\geqslant 0,
\]
and hence the inequalities
\[
0<r_{n-1}<L_{2},\quad 0<r_{n-2}<L_{3},\quad 0<r_{n-3}<L_{4},\quad \ldots, \quad 0\leqslant r_{1}<L_{n}.
\]
Therefore, the number of terms in the outer sum does not exceed $L_{2}L_{3}\ldots L_{n-1}(L_{n}+1)$. Thus,
\[
W_{n}(x) < \frac{1}{x}\,L_{2}L_{3}\ldots L_{n-1}(L_{n}+1),\quad U_{n}(x)< \frac{U_{n-1}(L_{1}(x))}{x-x^{-1}} + \frac{1}{x}\,L_{2}L_{3}\ldots L_{n-1}(L_{n}+1).
\]
Iterating the latter inequality yields the desired bound.
\end{proof}

\begin{corollary}\label{cor_1}
Let $\nu = L_{*}(x)$, $1 \leqslant n \leqslant \nu + 2$, and let
\[
\mu_{n}(x) = \nsum{n}_{2^{r_{n}} < x} 2^{-(r_{n}+1)},\quad \mu_{n} = \mu_{n}(+\infty).
\]
Then
\[
\mu_{1}(x) = \mu_{1} - \frac{2\theta_{1}}{x},\quad \mu_{n}(x) = \mu_{n} - \frac{2 \theta_{n}}{x}\,L_{2}\ldots L_{n}\quad\text{for}\quad n\geqslant 2.
\]
\end{corollary}

\begin{lemma}\label{lemma_8}
Let $n \geqslant 2$. Then the following identity holds:
\[
\mu_{n} = \nsum{n} 2^{-(r_{n}+1)} = \nsum{n-1} \frac{2^{-(r_{n-1}+1)}}{2^{2^{\scriptstyle r_{n-1}}} - 2^{-2^{\scriptstyle r_{n-1}}}}.
\]
\end{lemma}

\begin{proof}
For fixed $r_{1}, \dots, r_{n-1}$, it suffices to set
\[
r_{n} = r_{n-1} + 2^{r_{n-1}}(2t + 1)
\]
and sum the expression $2^{-(r_{n}+1)}$ over all $t \geqslant 0$.
\end{proof}

Let $r \geqslant 1$. Denote by $\mu_{n,r}$ the sum of the quantities $2^{-(r_{n}+1)}$ taken over all tuples $r_{1}, r_{2}, \dots, r_{n}$ satisfying conditions \eqref{lab_2_2} subject to the additional constraint $r_{1}=r$.

\begin{lemma}\label{lemma_9}
For any $r \geqslant 1$ and $n \geqslant 2$, the following inequalities hold:
\[
\mu_{n,r} < \frac{\mu_{n-1,r}}{E_{n}(r) - E_{n}^{-1}(r)},\quad
\mu_{n,r} < \frac{2^{-(r+1)}}{\displaystyle \prod_{j=2}^{n}\bigl(E_{j}(r)-E_{j}^{-1}(r)\bigr)}.
\]
\end{lemma}

\begin{proof}
To prove the first assertion, it suffices to observe that for every tuple $r_{2}, \dots, r_{n-1}$ the inequalities
\[
r_{2} \geqslant 2^{r_{1}} = 2^{r} = E_{1}(r), \quad r_{3} > 2^{r_{2}} > E_{2}(r), \quad \ldots, \quad r_{n-1} > E_{n-2}(r)
\]
hold, and to apply the argument from Lemma~\ref{lemma_8}. The second inequality follows by repeated application of the first.
\end{proof}

\begin{corollary}\label{cor_2}
For every $n \geqslant 2$, the following inequality holds:
\[
\mu_{n} < \frac{\mu_{n-1}}{E_{n-1} - E_{n-1}^{-1}}.
\]
\end{corollary}

\begin{proof}
Indeed, observing that $E_{n}(0) = E_{n-1}(1) = E_{n-1}$, by Lemma~\ref{lemma_9} we obtain
\begin{multline*}
\mu_{n} = \sum_{r=0}^{+\infty}\mu_{n,r} = \sum_{r=0}^{+\infty} \nsum{n}_{r_{1}=r}2^{-(r_{n}+1)} < \sum_{r=0}^{+\infty} \frac{\mu_{n-1,r}}{E_{n}(r) - E_{n}^{-1}(r)} < \\
< \frac{1}{E_{n}(0)-E_{n}^{-1}(0)}\sum\limits_{r=0}^{+\infty}\mu_{n-1,r} = \frac{1}{E_{n-1} - E_{n-1}^{-1}} \sum_{r=0}^{+\infty} \mu_{n-1,r} =
\frac{\mu_{n-1}}{E_{n-1} - E_{n-1}^{-1}}.
\end{multline*}
\end{proof}

\section{Asymptotics of $\boldsymbol{\mathscr{M}_{k}(x)}$, $\boldsymbol{A_{k}(x)}$, and $\boldsymbol{B_{k}(x)}$}

Since the equality $n = s(n)$ holds for every odd integer $n$, the set $B_{0}$ is empty, so that $M_{0} = A_{0}$.
Integers $a$ not representable in the form $a = s(n)$ occur fairly regularly. Computations of the values of $M_{0}(x)$ for relatively small $x$ lead to Table~\ref{tab_1} (see below).

\begin{table}[htbp]
\centering
\begin{tabular}{|r|r||r|r|}
\hline
$x$ & $M_{0}(x)$ & $x$ & $M_{0}(x)$ \\
\hline
10 & 3 & 10\,000 & 3411 \\
\hline
50 & 16 & 50\,000 & 17\,059 \\
\hline
100 & 34 & 100\,000 & 34\,118 \\
\hline
500 & 170 & 500\,000 & 170\,588 \\
\hline
1000 & 342 & 1\,000\,000 & 341\,177 \\
\hline
5000 & 1706 & 5\,000\,000 & 1\,705\,885 \\
\hline
\end{tabular}
\caption{Values of $M_{0}(x)$.}
\label{tab_1}
\end{table}

Moreover, as $x$ grows, the ratio $M_{0}(x)/x$ approaches $0.341\ldots$. The following theorem establishes the existence of this limit and provides an explicit expression for it.

\begin{theorem}\label{th_1}
As $x \to +\infty$, the asymptotic formula
\[
M_{0}(x) = \alpha_{0} x + O\bigl((\ln x)(\ln \ln x)^{2}\bigr)
\]
holds, where
\[
\alpha_{0} = \sum\limits_{n=2}^{+\infty}(-1)^{n}\nsum{n}2^{-(r_{n}+1)} = 0.34117\,69511\,65239\,61325\ldots.
\]
\end{theorem}

\begin{proof}
Clearly, $M_{0}(x) = [x] - M(x)$, where $M(x)$ is the number of positive integers $a \leqslant x$ belonging to the union of the progressions $\mathscr{F}(r)$, $r\geqslant 0$.
By the inclusion--exclusion principle,
\[
M(x) = \sum\limits_{r_{1}=0}^{+\infty}F(r_{1};x) - \sum\limits_{\substack{r_{1},r_{2}=0 \\ r_{1}<r_{2}}}^{+\infty}F(r_{1},r_{2};x) + \ldots + (-1)^{n-1}\sum\limits_{\substack{r_{1},\ldots, r_{n}=0 \\ r_{1}<\ldots < r_{n}}}^{+\infty}F(r_{1},\ldots, r_{n};x) + \ldots\;.
\]
Here, $F(r_{1},\ldots, r_{n};x)$ denotes the number of positive integers not exceeding $x$ that belong to the intersection of the progressions $\mathscr{F}(r_{1}),\ldots, \mathscr{F}(r_{n})$. By Lemma~\ref{lemma_2}, a nonzero contribution comes only from those tuples that satisfy condition \eqref{lab_2_2}. If $r_{1},\ldots,r_{n}$ is such a tuple, then, as is easily verified, $r_{j+2}>E_{j}$ for all $j = 0,1,\ldots,n-2$. At the same time, there must exist at least one integer $b$ not exceeding $x$ in the indicated intersection of progressions. For this $b$, we have
\[
b\equiv r_{n} + 2^{r_{n}}\pmod{2^{r_{n}+1}}.
\]
Consequently, $2^{r_{n}}<b\leqslant x$ and $E_{n-1}\leqslant x$. Hence, $n\leqslant \nu+1$, where $\nu = L_{*}(x)$. Thus, the number of multiple sums in the formula for $M(x)$ is finite and does not exceed $\nu+1$. Clearly, the set of tuples corresponding to nonzero terms $F(r_{1},\ldots, r_{n};x)$ is also finite.

Next, suppose that $F(r_{1},\ldots, r_{n};x)\ne 0$. Then the tuple $r_{1},\ldots, r_{n}$ satisfies \eqref{lab_2_2} and the indicated intersection of progressions coincides with $\mathscr{F}(r_{n})$. Therefore,
\[
F(r_{1},\ldots, r_{n};x) = F(r_{n};x) = \bigl[(x-r_{n})2^{-(r_{n}+1)}-1/2\bigr]+1 = x\,2^{-(r_{n}+1)} + \theta(r_{n};x),
\]
whence
\[
\sum\limits_{\substack{r_{1},\ldots, r_{n}=0 \\ r_{1}<\ldots < r_{n}}}^{+\infty}F(r_{1},\ldots, r_{n};x) = \nsum{n}_{2^{r_{n}}<x}\bigl(x\,2^{-(r_{n}+1)} + \theta(r_{n};x)\bigr).
\]
Just as in the proof of Lemma~\ref{lemma_7}, we conclude that the contribution from the terms $\theta(r_{n};x)$ does not exceed in absolute value the product
$L_{1}L_{2}\ldots (L_{n}+1)$. If $n\geqslant 4$, then
\[
L_{1}L_{2}\ldots (L_{n}+1) \leqslant 2L_{1}L_{2}L_{3}L_{4}^{n-3}\leqslant L_{1}L_{2}L_{3}L_{4}^{L_{4}} < L_{1}L_{2}L_{3}L_{2}^{1/3} < 0.5L_{1}L_{2}^{3/2}.
\]
The same bound also holds for $1\leqslant n\leqslant 3$. Consequently,
\[
\sum\limits_{\substack{r_{1},\ldots, r_{n}=0 \\ r_{1}<\ldots < r_{n}}}^{+\infty}F(r_{1},\ldots, r_{n};x) = x\,\mu_{n}(x) + 0.5\theta_{n}L_{1}L_{2}^{3/2}.
\]
Next, applying Corollary~\ref{cor_1}, we replace the sum $\mu_{n}(x)$ by $\mu_{n}$. Thus we obtain
\[
\sum\limits_{\substack{r_{1},\ldots, r_{n}=0 \\ r_{1}<\ldots < r_{n}}}^{+\infty}F(r_{1},\ldots, r_{n};x) = x\,\mu_{n} + \theta_{n}'L_{1}L_{2}^{3/2}.
\]
Hence,
\[
M(x) = \sum\limits_{n=1}^{\nu+1}(-1)^{n-1}\bigl(x\,\mu_{n} + \theta_{n}L_{1}L_{2}^{3/2}\bigr) = x\sum\limits_{n=1}^{\nu+1}(-1)^{n-1}\mu_{n} + \theta L_{1}L_{2}^{3/2}L_{*}(x).
\]
We now replace the alternating sum in the last equality by an infinite series. By Lemma~\ref{lemma_9} and Corollary~\ref{cor_2}, the error resulting from this replacement does not exceed in absolute value
\begin{multline*}
\mu_{\nu+2} - (\mu_{\nu+3} - \mu_{\nu+4}) - (\mu_{\nu+5} - \mu_{\nu+6}) - \ldots < \mu_{\nu+2} = \sum\limits_{r=0}^{+\infty}\mu_{\nu+2,r} \leqslant \\
\leqslant \sum\limits_{r=0}^{+\infty}\frac{2^{-(r+1)}}{\displaystyle \prod\limits_{j=2}^{\nu+2}\bigl(E_{j}(r)-E^{-1}_{j}(r)\bigr)} < \frac{1}{E_{\nu+2}(0)-E^{-1}_{\nu+2}(0)} =
\frac{1}{E_{\nu+1}-E^{-1}_{\nu+1}}.
\end{multline*}
However, $E_{\nu+1}>x$, so the error in question does not exceed $1/(x-x^{-1})<2/x$. Finally, we obtain
\[
M(x) = \mu\,x + \theta(2 + L_{1}L_{2}^{3/2}L_{*}(x)) = \mu\,x + O((\ln{x})(\ln\ln{x})^{2}),
\]
where
\[
\mu = \sum\limits_{n=1}^{+\infty}(-1)^{n-1}\mu_{n}.
\]
Returning to the quantity $M_{0}(x) = A_{0}(x)$, we find that
\[
M_{0}(x) = A_{0}(x) = \alpha_{0}x + O((\ln{x})(\ln\ln{x})^{2}),\quad \alpha_{0} = 1-\mu.
\]
Since
\[
\mu_{1} = \sum\limits_{r_{1}=0}^{+\infty}2^{-(r_{1}+1)} = 1,\quad\text{it follows that}\quad \alpha_{0} = \sum\limits_{n=2}^{+\infty}(-1)^{n}\mu_{n}.
\]
Computing the first few terms of the series for $\alpha_{0}$ yields
\begin{align*}
& \mu_{2} = \sum\limits_{r_{1}=0}^{+\infty}\frac{2^{-(r_{1}+1)}}{2^{2^{\scriptstyle r_{1}\mathstrut}}-2^{-2^{\scriptstyle r_{1}\mathstrut}}} = 0.40808\,77584\,4604\ldots,\\
& \mu_{3} = \sum\limits_{r_{1}=0}^{+\infty}\sum\limits_{r_{2}\in \mathscr{G}(r_{1})}\frac{2^{-(r_{2}+1)}}{2^{2^{\scriptstyle r_{2}\mathstrut}}-2^{-2^{\scriptstyle r_{2}\mathstrut}}} = 0.06715\,79516\,45647\,39\ldots,\\
& \mu_{4} = \sum\limits_{r_{1}=0}^{+\infty}\sum\limits_{r_{2}\in \mathscr{G}(r_{1})}\sum\limits_{r_{3}\in \mathscr{G}(r_{2})}\frac{2^{-(r_{3}+1)}}{2^{2^{\scriptstyle r_{3}\mathstrut}}-2^{-2^{\scriptstyle r_{3}\mathstrut}}} = 0.00024\,41443\,64842\,215\ldots,\\[6pt]
& \mu_{5} < 2^{-2059}.
\end{align*}
Thus,
\[
\alpha_{0} = 0.34117\,69511\,65239\,61325\ldots.
\]
\end{proof}
Denote by $\mathscr{A}_{k}$ and $\mathscr{B}_{k}$ the sets of all $r \in \mathscr{M}_{k}$ for which the progression $\mathscr{F}(r)$ consists solely of even (respectively, odd) integers. Clearly, $\mathscr{B}_{1} = \{0\}$, and for $k\geqslant 2$ the sets $\mathscr{A}_{k}$ and $\mathscr{B}_{k}$ coincide with the sets of even (respectively, odd) elements of $\mathscr{M}_{k}$. In particular,
\begin{align*}
& \mathscr{A}_{1} = \mathscr{M}_{1}\setminus \{0\},\\
& \mathscr{A}_{2} = \{6, 14, 20, 22, 30, 38, 46, 52, 54, 62, 78, 84, 86, 94,\ldots\},\\
& \mathscr{A}_{3} = \{70, 198, 326,\ldots\},\\[6pt]
& \mathscr{A}_{4} = \{70 + 2^{70}, 70 + 3\cdot 2^{70}, \ldots\}.
\end{align*}
A verbatim repetition of the arguments used in the proof of Theorem~\ref{th_1} leads to the following result.

\begin{theorem}\label{th_2}
For any fixed $k$, as $x \to +\infty$, the following asymptotic formulas hold:
\begin{align*}
& A_{k}(x) = \alpha_{k} x + O(R), \quad B_{k}(x) = \beta_{k} x + O(R), \quad R = (\ln x)(\ln\ln x)^{2}, \\
& \alpha_{k} = \sum_{r \in \mathscr{A}_{k}} \sum_{n=1}^{+\infty} (-1)^{n-1} \mu_{n,r}, \quad \beta_{k} = \sum_{r \in \mathscr{B}_{k}} \sum_{n=1}^{+\infty} (-1)^{n-1} \mu_{n,r}.
\end{align*}
\end{theorem}

\section{Behavior of $\boldsymbol{\alpha_{k}}$ and $\boldsymbol{\beta_{k}}$ for Growing $\boldsymbol{k}$}

The values of $\alpha_{k}$ and $\beta_{k}$ decay abnormally rapidly as $k$ grows. To describe their behavior, we will need several auxiliary estimates.

\begin{lemma}\label{lemma_10}
For every $k \geqslant 1$, the following inequalities hold:
\[
\sum_{r \in X} \left( 2^{-(r+1)} - \frac{2^{-(r+1)}}{2^{2^{r}} - 2^{-2^{r}}} \right) < x < \sum_{r \in X} 2^{-(r+1)},
\]
where $x$ is either $\alpha_{k}$ or $\beta_{k}$, and $X$ is the corresponding set $\mathscr{A}_{k}$ or $\mathscr{B}_{k}$.
\end{lemma}

\begin{proof}
From Lemma~\ref{lemma_9}, we deduce that $\mu_{n,r} < \mu_{n-1,r}$ for all $n \geqslant 2$ and $r \geqslant 0$. Consequently,
\[
\mu_{1,r} - \mu_{2,r} < \sum_{n=1}^{\infty} (-1)^{n-1} \mu_{n,r} < \mu_{1,r}.
\]
Summing both sides of this inequality over all $r$ in $\mathscr{A}_{k}$ (respectively, $\mathscr{B}_{k}$), we obtain the desired result.
\end{proof}

Denote by $\omega_{k}$ the smallest element of the set $\mathscr{A}_{k}$, and by $\Gamma_{k}$ the distance from it to the next element of $\mathscr{A}_{k}$. Furthermore, let $\pi_{k}$ and $\Delta_{k}$ denote the corresponding quantities for the set $\mathscr{B}_{k}$ (the quantity $\Delta_{1}$ is undefined, since $\mathscr{B}_{1}$ consists of a single element: $\mathscr{B}_{1} = \{0\}$).

\begin{lemma}\label{lemma_11}
The quantities $\omega_{k}$ and $\pi_{k}$ satisfy the recurrence relations
\[
\omega_{k} = \omega_{k-1} + 2^{\omega_{k-1}}, \quad \pi_{k} = \pi_{k-1} + 2^{\pi_{k-1}}
\]
with the initial conditions $\omega_{1} = 2$ and $\pi_{1} = 0$, while $\Gamma_{k}$ and $\Delta_{k}$ satisfy
\[
\Gamma_{k} = 2^{\omega_{k-1}+1}, \quad \Delta_{k} = 2^{\pi_{k-1}+1}.
\]
Moreover, for $k \geqslant 2$, the first $\sigma_{k} = 2^{\Gamma_{k-1}-1}$ elements of $\mathscr{A}_{k}$ have the form
\[
\omega_{k-1} + 2^{\omega_{k-1}}(2s+1), \quad 0 \leqslant s < \sigma_{k},
\]
and the first $\tau_{k} = 2^{\Delta_{k-1}-1}$ elements of $\mathscr{B}_{k}$ have the form
\[
\pi_{k-1} + 2^{\pi_{k-1}}(2t+1), \quad 0 \leqslant t < \tau_{k}.
\]
\end{lemma}

\begin{proof}
We prove the assertion of the lemma for the sets $\mathscr{A}_{k}$ by induction on $k$ (the argument for $\mathscr{B}_{k}$ is analogous).

For the sets $\mathscr{A}_{1}$ and $\mathscr{A}_{2}$, the equalities $\omega_{1} = 2$, $\Gamma_{1} = 2$, and $\omega_{2} = 6$, $\Gamma_{2} = 8$ are obvious, while the first $3$ elements of $\mathscr{A}_{2}$ have the form
\[
6 = \omega_{1} + 2^{\omega_{1}}, \quad 14 = \omega_{1} + 3 \cdot 2^{\omega_{1}}, \quad \text{and} \quad 22 = \omega_{1} + 5 \cdot 2^{\omega_{1}}.
\]
Suppose that the assertion has been proved for all $k \leqslant m$, and let us prove it for $k = m+1$.

Let $\rho_{1} < \rho_{2} < \ldots < \rho_{n} < \ldots$ be all the elements of $\mathscr{A}_{m}$, so that $\rho_{1} = \omega_{m}$ and $\rho_{2} = \omega_{m} + \Gamma_{m}$. According to the construction of $\mathscr{A}_{m+1}$, it includes the smallest elements of the progressions $\mathscr{F}(\rho_{1})$, $\mathscr{F}(\rho_{2})$, $\ldots$, $\mathscr{F}(\rho_{n})$, $\ldots$. They have the form
\[
\rho_{1} + 2^{\rho_{1}} = \omega_{m} + 2^{\omega_{m}}, \quad \rho_{2} + 2^{\rho_{2}},\quad  \ldots, \quad \rho_{n} + 2^{\rho_{n}}, \quad \ldots
\]
and clearly form a strictly increasing sequence.

Since $\mathscr{A}_{m+1}$ is obtained by removing certain elements from the progressions $\mathscr{G}(\rho_{1})$, $\mathscr{G}(\rho_{2})$, $\ldots,$ $\mathscr{G}(\rho_{n}), \ldots$, the element $\rho_{1} + 2^{\rho_{1}}$ is the smallest in $\mathscr{A}_{m+1}$:
\[
\omega_{m+1} = \rho_{1} + 2^{\rho_{1}} = \omega_{m} + 2^{\omega_{m}}.
\]
Next, the progression $\mathscr{G}(\rho_{1}) = \mathscr{G}(\omega_{m})$ consists of integers of the form
\begin{equation}\label{lab_6_1}
\omega_{m} + 2^{\omega_{m}}(2s+1), \quad s \geqslant 0.
\end{equation}
In constructing the set $\mathscr{G}_{\rho_{1}}$ from $\mathscr{G}(\rho_{1})$, we remove the elements of certain of the sets
\[
\mathscr{G}(\omega_{m} + 2^{\omega_{m}}(2s+1)), \quad s \geqslant 0,
\]
that is, we remove, for certain values of $s \geqslant 0$, progressions of the form
\[
\omega_{m} + 2^{\omega_{m}}(2s+1) + 2^{\omega_{m} + 2^{\omega_{m}}(2s+1)}(2t+1), \quad t \geqslant 0.
\]
Clearly, the smallest of the removed elements cannot be less than
\begin{equation}\label{lab_6_2}
\omega_{m} + 2^{\omega_{m}} + 2^{\omega_{m} + 2^{\scriptstyle\,\omega_{m}}} = \omega_{m} + 2^{\omega_{m}}\left(2^{2^{\scriptstyle\,\omega_{m}}} + 1\right).
\end{equation}
However, the terms of the progression \eqref{lab_6_1} corresponding to $0 \leqslant s < 2^{2^{\omega_{m}}-1}$ are strictly less than the number in \eqref{lab_6_2}. Consequently, all of them belong to $\mathscr{A}_{m+1}$ (although they need not be consecutive elements of this set).

To determine which exact numbers in \eqref{lab_6_1} satisfying $0 \leqslant s < 2^{2^{\omega_{m}}-1}$ are guaranteed to be consecutive elements of $\mathscr{A}_{m+1}$, we observe the following.

The set $\mathscr{A}_{m+1}$ is obtained as the disjoint union of the sets $\mathscr{G}_{\rho_{1}}$, $\mathscr{G}_{\rho_{2}}$, $\ldots$, $\mathscr{G}_{\rho_{n}}, \ldots$. The smallest element of $\mathscr{G}_{\rho_{2}}$ is the first term of the progression $\mathscr{G}(\rho_{2})$, namely
\[
\tau = \rho_{2} + 2^{\rho_{2}} = \omega_{m} + \Gamma_{m} + 2^{\omega_{m} + \Gamma_{m}}.
\]
All other elements of $\mathscr{G}_{\rho_{2}}$, as well as all elements of the sets $\mathscr{G}_{\rho_{i}}$, $i \geqslant 3$, exceed $\tau$. It is easy to check that all terms of \eqref{lab_6_1} corresponding to $0 \leqslant s < 2^{\Gamma_{m}-1}$ are strictly less than $\tau$. By the induction hypothesis, $\Gamma_{m} = 2^{\omega_{m-1}+1}$. Hence,
\[
\Gamma_{m} < 2^{\omega_{m-1} + 2^{\scriptstyle\,\omega_{m-1}}} = 2^{\omega_{m}},
\]
and therefore
\[
2^{\Gamma_{m}-1} = \frac{1}{2}\,2^{\Gamma_{m}} < \frac{1}{2}\,2^{2^{\scriptstyle\,\omega_{m}}} = 2^{2^{\scriptstyle\,\omega_{m}}-1}.
\]
Consequently, the terms of \eqref{lab_6_1} corresponding to $0 \leqslant s < 2^{\Gamma_{m}-1}$ are indeed consecutive elements of $\mathscr{A}_{m+1}$. In particular, the first two elements of $\mathscr{A}_{m+1}$ coincide with $\omega_{m} + 2^{\omega_{m}}$ and $\omega_{m} + 3 \cdot 2^{\omega_{m}}$, and their difference $\Gamma_{m+1}$ is equal to $2^{\omega_{m}+1}$. The lemma is proved.
\end{proof}

Tables~\ref{tab_2} and \ref{tab_3} give the values of the quantities $\omega_k$, $\Gamma_k$, $\sigma_k = 2^{\Gamma_{k-1}-1}$, $\pi_k$, $\Delta_k$, and $\tau_k = 2^{\Delta_{k-1}-1}$ for small values of $k$.

Since the first elements of $\mathscr{B}_2$ are $1, 5, 9, 13, 17, 21, 25, 29, 33$ and belong to the progression $\pi_1 + 2^{\pi_1} \pmod{2^{\pi_1+1}}$, we may set $\tau_{2} = 9$.

Let $X$ be a nonempty subset of $\mathbb{N} \cup \{0\} = \mathscr{F}$. Denote by $u(X)$ and $v(X)$ the sums
\[
\sum_{r \in X} 2^{-(r+1)} \quad \text{and} \quad \sum_{r \in X} \frac{2^{-(r+1)}}{2^{2^{\scriptstyle\, r}} - 2^{-2^{\scriptstyle\,r}}},
\]
respectively. Then the inequalities of Lemma~\ref{lemma_10} can be written as
\begin{equation}\label{lab_6_3}
\begin{aligned}
u(\mathscr{A}_{k}) - v(\mathscr{A}_{k}) &< \alpha_k < u(\mathscr{A}_{k}), \\
u(\mathscr{B}_{k}) - v(\mathscr{B}_{k}) &< \beta_k < u(\mathscr{B}_{k}).
\end{aligned}
\end{equation}

The following lemmas describe the behavior of the quantities $u(X)$ and $v(X)$, for $X = \mathscr{A}_{k}, \mathscr{B}_{k}$, as $k$ grows.

\begin{lemma}\label{lemma_12}
For every $k \ge 2$, the following equalities hold:
\begin{align*}
u(\mathscr{A}_{k}) &= \mathfrak{a}_{k} + \theta_k \cdot \frac{2^{-(\omega_{k-1}+1)}}{2^{2^{\scriptstyle \,\omega_{k-1}}(2\sigma_k - 1)}}, \qquad \mathfrak{a}_{k} = \frac{2^{-(\omega_{k-1}+1)}}{2^{2^{\scriptstyle \, \omega_{k-1}}} - 2^{-2^{\scriptstyle \,\omega_{k-1}}}}, \\
u(\mathscr{B}_{k}) &= \mathfrak{b}_{k} + \theta'_k \cdot \frac{2^{-(\pi_{k-1}+1)}}{2^{2^{\scriptstyle \,\pi_{k-1}}(2\tau_k - 1)}},\qquad \mathfrak{b}_{k} = \frac{2^{-(\pi_{k-1}+1)}}{2^{2^{\scriptstyle \,\pi_{k-1}}}-2^{-2^{\scriptstyle \,\pi_{k-1}}}}.
\end{align*}
\end{lemma}

\begin{proof}
We prove only the first equality; the second is established analogously. Set
\[
x_k = \sum_{s=0}^{\sigma_k - 1} \frac{2^{-(\omega_{k-1}+1)}}{2^{2^{\scriptstyle \,\omega_{k-1}}(2s+1)}}, \qquad y_k = \sum_{s=\sigma_k}^{+\infty} \frac{2^{-(\omega_{k-1}+1)}}{2^{2^{\scriptstyle \,\omega_{k-1}}(2s+1)}},
\]
so that
\[
x_k + y_k = \sum_{s=0}^{+\infty} \frac{2^{-(\omega_{k-1}+1)}}{2^{2^{\scriptstyle \,\omega_{k-1}}(2s+1)}} = \frac{2^{-(\omega_{k-1}+1)}}{2^{2^{\scriptstyle \,\omega_{k-1}}} - 2^{-2^{\scriptstyle \,\omega_{k-1}}}} = \mathfrak{a}_{k}.
\]
Next, set
\[
r_k = \omega_{k-1} + 2^{\omega_{k-1}}(2\sigma_k - 1), \qquad \varepsilon_k = \sum_{r=r_k+1}^{+\infty} 2^{-(r+1)} = \frac{1}{2^{r_k+1}}.
\]
Then Lemmas~\ref{lemma_10} and \ref{lemma_11} imply the inequalities
\[
x_k < u(\mathscr{A}_{k}) < x_k + \varepsilon_k,
\]
or, equivalently,
\[
\mathfrak{a}_{k} - y_k < u(\mathscr{A}_{k}) < \mathfrak{a}_{k} - y_k + \varepsilon_k.
\]
Hence,
\[
y_k - \varepsilon_k < \mathfrak{a}_{k} - u(\mathscr{A}_{k}) < y_k,
\]
and all the more so
\[
-\varepsilon_k < \mathfrak{a}_{k} - u(\mathscr{A}_{k}) < y_k.
\]
Thus,
\[
u(\mathscr{A}_{k}) = \mathfrak{a}_{k} + \vth \cdot \max(\varepsilon_k, y_k).
\]
However,
\[
y_k = \frac{2^{-(\omega_{k-1}+1)}}{\bigl(2^{2^{\scriptstyle \,\omega_{k-1}}} - 2^{-2^{\scriptstyle \,\omega_{k-1}}}\bigr) \cdot 2^{2\sigma_k \cdot 2^{\scriptstyle \,\omega_{k-1}}}} < \frac{2^{-(\omega_{k-1}+1)}}{2^{2\sigma_k \cdot 2^{\scriptstyle \,\omega_{k-1}}}} < \frac{2^{-(\omega_{k-1}+1)}}{2^{(2\sigma_k - 1)2^{\omega_{k-1}}}} = 2^{-(r_k+1)} = \varepsilon_k.
\]
The assertion of the lemma follows immediately from this.
\end{proof}

\begin{theorem}\label{th_3}
For every $k \ge 2$, the following equalities hold:
\[
\alpha_k = \mathfrak{a}_k \Bigl(1 + \theta_1 \cdot 2^{-2 \cdot 2^{\scriptstyle \omega_{k-1}}(\sigma_k - 1)}\Bigr), \quad \beta_k = \mathfrak{b}_k \Bigl(1 + \theta_2 \cdot 2^{-2 \cdot 2^{\scriptstyle \pi_{k-1}}(\tau_k - 1)}\Bigr).
\]
\end{theorem}

\begin{proof}
Since $\omega_k$ is the smallest element of $\mathscr{A}_{k}$, we have
\[
v(\mathscr{A}_{k}) = \sum_{r \in \mathscr{A}_{k}} \frac{2^{-(r+1)}}{2^{2^{\scriptstyle \,r}} - 2^{-2^{\scriptstyle \,r}}} \leqslant\frac{1}{2^{2^{\scriptstyle \,\omega_k}} - 2^{-2^{\scriptstyle \,\omega_k}}} \sum_{r \in \mathscr{A}_{k}} 2^{-(r+1)} = \frac{u(\mathscr{A}_{k})}{2^{2^{\scriptstyle \,\omega_k}} - 2^{-2^{\scriptstyle \,\omega_k}}}.
\]
Using Lemma~\ref{lemma_12} together with inequalities \eqref{lab_6_3}, we obtain
\[
\alpha_k = u(\mathscr{A}_{k}) \bigl(1 + \theta'_1 \delta_1\bigr) = \frac{2^{-(\omega_{k-1}+1)}}{2^{2^{\scriptstyle \,\omega_{k-1}}} - 2^{-2^{\scriptstyle \,\omega_{k-1}}}}\,(1 + \theta \delta)(1 + \theta'_1 \delta_1),
\]
where
\[
\delta = \frac{2^{2^{\scriptstyle \,\omega_{k-1}}} - 2^{-2^{\scriptstyle \,\omega_{k-1}}}}{2^{2^{\scriptstyle \,\omega_{k-1}}(2\sigma_k - 1)}}, \qquad \delta_1 = \frac{1}{2^{2^{\scriptstyle \,\omega_k}} - 2^{-2^{\scriptstyle \,\omega_k}}}.
\]
Writing $\alpha_k$ in the form $\mathfrak{a}_k (1 + \varepsilon_k)$, we get
\[
|\varepsilon_k| \leqslant\delta + \delta_1 + \delta \delta_1 < \delta + \frac{3}{2}\,\delta_1 < \delta + \frac{1}{2^{2^{\scriptstyle \,\omega_k}-1}} 
= \frac{2^{2^{\scriptstyle \,\omega_{k-1}}}}{2^{2^{\scriptstyle \,\omega_{k-1}}(2\sigma_k - 1)}} - \frac{1}{2^{2\sigma_k \cdot 2^{\omega_{k-1}}}} + \frac{1}{2^{2^{\scriptstyle \,\omega_k}-1}}.
\]
Note now that
\[
2\sigma_k \cdot 2^{\omega_{k-1}} = 2^{\omega_{k-1} + \Gamma_{k-1}}.
\]
Above, however, we found that $\Gamma_{k-1} < 2^{\omega_{k-1}}$. Hence,
\[
2\sigma_k \cdot 2^{\omega_{k-1}} \leqslant2^{\omega_{k-1} + 2^{\scriptstyle \,\omega_{k-1}} - 1} = \frac{1}{2} \cdot 2^{\omega_k} \leqslant2^{\omega_k} - 1.
\]
Consequently,
\[
|\varepsilon_k| \leqslant\frac{2^{2^{\scriptstyle \,\omega_{k-1}}}}{2^{2^{\scriptstyle \,\omega_{k-1}}(2\sigma_k - 1)}} = 2^{-2(\sigma_k - 1) \cdot 2^{\scriptstyle \,\omega_{k-1}}}.
\]
\end{proof}

\begin{table}[ht]
\small
\setlength{\tabcolsep}{3.5pt}
\renewcommand{\arraystretch}{1.2}

\newsavebox{\tabtwo}
\newsavebox{\tabthree}

\savebox{\tabtwo}{%
\begin{tabular}{|c|c|c|c|}
\hline
$k$ & $\omega_k$ & $\Gamma_k$ & $\sigma_k$ \\
\hline
$1$ & $2$ & $2$ & --- \\
\hline
$2$ & $6$ & $8$ & $2$ \\
\hline
$3$ & $70$ & $128$ & $32$ \\
\hline
$4$ & $70 + 2^{70}$ & $2^{71}$ & $2^{69}$\rule[-6pt]{0pt}{19pt} \\
\hline
$5$ & $70 + 2^{70} + 2^{70+2^{70}}$ & $2^{71+2^{70}}$ & $2^{69+2^{70}}$\rule[-7pt]{0pt}{22pt} \\
\hline
\end{tabular}%
}

\savebox{\tabthree}{%
\begin{tabular}{|c|c|c|c|}
\hline
$k$ & $\pi_k$ & $\Delta_k$ & $\tau_k$ \\
\hline
$1$ & $0$ & --- & --- \\
\hline
$2$ & $1$ & $2$ & $9$ \\
\hline
$3$ & $3$ & $4$ & $2$ \\
\hline
$4$ & $11$ & $16$ & $8$ \\
\hline
$5$ & $2059$ & $4096$ & $2^{15}$ \\
\hline
$6$ & $2059 + 2^{2059}$ & $2^{2060}$ & $2^{4095}$\rule[-6pt]{0pt}{19pt} \\
\hline
$7$ & $2059 + 2^{2059} + 2^{2059+2^{2059}}$ & $2^{2060+2^{2059}}$ & $2^{2^{2060}-1}$\rule[-7pt]{0pt}{22pt} \\
\hline
\end{tabular}%
}

\noindent
\begin{minipage}[t]{\wd\tabtwo}
\usebox{\tabtwo}
\caption[Values of $\omega_{k}$, $\Gamma_{k}$, and $\sigma_{k}$ for $1\leqslant k \leqslant 5$.]{Values of $\omega_{k}$, $\Gamma_{k}$, and $\sigma_{k}$ \\ for $1\leqslant k \leqslant 5$.}
\label{tab_2}
\end{minipage}%
\hfill
\begin{minipage}[t]{\wd\tabthree}
\usebox{\tabthree}
\caption[Values of $\pi_{k}$, $\Delta_{k}$, and $\tau_{k}$ for $1\leqslant k \leqslant 7$.]{Values of $\pi_{k}$, $\Delta_{k}$, and $\tau_{k}$ \\ for $1\leqslant k \leqslant 7$.}
\label{tab_3}
\end{minipage}

\end{table}

\begin{remark}
For large values of $k$, the following asymptotic relations hold:
\[
\mathfrak{a}_{k} = \frac{2^{-(\omega_{k-1}+2^{\scriptstyle\,\omega_{k-1}}+1)}}{1-4^{-2^{\scriptstyle\,\omega_{k-1}}}}\sim 2^{-(\omega_{k}+1)},\quad \mathfrak{b}_{k}
= \frac{2^{-(\pi_{k-1}+2^{\scriptstyle\,\pi_{k-1}}+1)}}{1-4^{-2^{\scriptstyle\,\pi_{k-1}}}}\sim 2^{-(\pi_{k}+1)}.
\]
\end{remark}

\begin{remark}
Virtually all results of this paper can be extended to the case of the function $s_{p}(n) = n-\nu_{p}(n)$, where $p\geqslant 3$ is a prime number and $\nu_{p}(n)$ is the exponent of the highest power of $p$ dividing $n$.
\end{remark}

\end{document}